\documentclass{birkjour}

\usepackage{amssymb}
\usepackage{enumitem}
\usepackage{cite}
\usepackage[hidelinks]{hyperref}
\hypersetup{
  pdftitle={Extremal phenomena and singular limits in a nonhomogeneous Kirchhoff problem in R³},
  pdfauthor={Steffânio Moreno de Sousa, Thiago Ferreira Cacau, Edson Alves da Silva Junior},
  pdflang={en}
}

\newtheorem{theorem}{Theorem}[section]
\newtheorem{proposition}[theorem]{Proposition}
\newtheorem{lemma}[theorem]{Lemma}
\newtheorem{corollary}[theorem]{Corollary}
\theoremstyle{definition}

\theoremstyle{remark}
\newtheorem{remark}[theorem]{Remark}
\numberwithin{equation}{section}

\renewcommand{\subjclassname}{Mathematics Subject Classification (2000)}

\begin{document}

\title[Extremal phenomena in a Kirchhoff problem]
{Extremal phenomena and singular limits in a nonhomogeneous Kirchhoff problem in $\mathbb{R}^3$}

\author[S. M. de Sousa]{Steff\^{a}nio Moreno de Sousa}
\address{Departamento de Matemática, Universidade Federal do Amazonas\\
Av. General Rodrigo Octávio, 6200, Coroado, Setor Norte\\
69080-900 Manaus, AM, Brazil}
\twoemails{steffanio.sousa@ufam.edu.br}{steffaniom@gmail.com}
\thanks{Steff\^{a}nio Moreno de Sousa is the corresponding author.}

\author[T. F. Cacau]{Thiago Ferreira Cacau}
\address{Departamento de Matemática, Universidade Federal do Amazonas\\
Av. General Rodrigo Octávio, 6200, Coroado, Setor Norte\\
69080-900 Manaus, AM, Brazil}
\email{thiagocacau1@gmail.com}

\author[E. A. da Silva Junior]{Edson Alves da Silva Junior}
\address{Departamento de Matemática, Universidade Federal do Amazonas\\
Av. General Rodrigo Octávio, 6200, Coroado, Setor Norte\\
69080-900 Manaus, AM, Brazil}
\email{edsonalvesjrsilva@gmail.com}


\begin{abstract}
We study the nonhomogeneous Kirchhoff problem
\[
-\left(1+\lambda\int_{\mathbb R^3}|\nabla u|^2\,dx\right)\Delta u
=
h(x)f(u)
\qquad\text{in }\mathbb R^3,
\]
where $h$ may change sign and $f$ has possibly different subquartic
behaviors at zero and at infinity. We describe how the solution structure
changes with the Kirchhoff parameter $\lambda$. For $\lambda<0$, we identify
an exceptional Palais--Smale level, obtain a mountain-pass solution below
this threshold, and determine its asymptotic behavior as
$\lambda\to-\infty$. For $\lambda>0$, two extremal parameters
$0<\lambda_0^*<\lambda^*$ govern the transition between minimization,
multiplicity, and nonexistence. We also show that the largest positive
parameter admitting a nontrivial solution is strictly smaller than
$\lambda^*$ under a local nonhomogeneity assumption on $f$. Under additional assumptions, we also
analyze the limiting regime $\lambda\to0$, showing a different asymptotic
behavior for the mountain-pass and minimizing branches.\end{abstract}
\maketitle

\section{Introduction}
Kirchhoff-type equations originate in the classical model introduced by Kirchhoff
for the study of elastic strings whose tension depends on the total deformation of
the string \cite{Kirchhoff1883}. The characteristic feature of this model is that
the coefficient of the principal part depends on an integral quantity involving the
unknown function, and hence the resulting equation is nonlocal. A mathematical
framework for this class of problems was later developed by Lions
\cite{Lions1978}, and since then Kirchhoff equations have been extensively studied
by variational methods; see, among many others,
\cite{AlvesCorreaMa2005,CorreaFigueiredo2006,AutuoriColasuonnoPucci2014,
FiscellaValdinoci2014,AmbrosioIsernia2018,PucciRadulescu2019, sms2020finer}.

Besides existence and multiplicity, an important question in this theory is to
understand how the set of solutions changes with respect to the Kirchhoff
parameter. In this direction, fibering maps, the Nehari manifold and nonlinear
Rayleigh quotients have proved particularly effective in detecting extremal
parameters and describing changes in the variational geometry; see
\cite{Nehari1960,Nehari1961,Pokhozhaev1990,Ilyasov2017,IlyasovSilva2018,santos2024multiplicity}.

A first result that is especially close to the present work is due to Silva
\cite{Silva2019}. For the homogeneous problem
\[
-\left(a+\lambda\int_{\Omega}|\nabla u|^2\,dx\right)\Delta u
=|u|^{\gamma-2}u,
\qquad 2<\gamma<4,
\]
posed on a bounded domain and with $\lambda>0$, two extremal parameters
\[
0<\lambda_0^*<\lambda^*
\]
were identified. The parameter $\lambda_0^*$ marks the transition of the
minimizing branch from negative to nonnegative energy, whereas $\lambda^*$
corresponds to the extremal value at which the Nehari set loses its
nontrivial points and the nontrivial solution branches collapse. In particular,
the analysis reveals the coexistence of a local-minimum solution and a
mountain-pass solution in the appropriate parameter range and gives a precise
description of the bifurcation diagram. This work made clear that the
Kirchhoff parameter is not merely a coefficient of the equation, but a genuine
bifurcation parameter governing the variational structure of the problem.

A different phenomenon was later observed in
\cite{SilvaSousaSantosYang2023}. There the Kirchhoff parameter was allowed to
be negative in a bounded domain perturbation of the classical
Brezis--Oswald problem. The analysis showed that crossing the axis
$\lambda=0$ may qualitatively change the solution diagram: while the
nonnegative regime is governed by the continuation of the Brezis--Oswald
solution, negative perturbations produce a second solution of mountain-pass
type. In particular, the coefficient
\[
1+\lambda\int_{\Omega}|\nabla u|^2\,dx
\]
becomes an essential part of the analysis, since for $\lambda<0$ the problem
must remain in the region where this coefficient is positive. Thus, negative
Kirchhoff parameters introduce a genuinely different variational regime rather
than a routine extension of the case $\lambda>0$.

More recently, the bounded domain restriction in the superlinear homogeneous
setting was removed in \cite{de2026existence}. The problem
\[
-\left(1+\lambda\int_{\mathbb R^3}|\nabla u|^2\,dx\right)\Delta u
=h(x)|u|^{\gamma-2}u
\qquad\text{in }\mathbb R^3,
\]
with $2<\gamma<4$, $\lambda>0$ and an indefinite spatial weight, was studied in
the whole space. Despite the loss of compactness of the Sobolev embedding, a
global variational description in terms of extremal parameters was obtained.
In particular, the local-minimum and mountain-pass branches persist up to an
extremal parameter at which they merge, while no nontrivial solution exists
above that threshold. This extends the bifurcation picture developed in
\cite{Silva2019} from bounded domains to $\mathbb R^3$ and from definite to
indefinite spatial coefficients.

The preceding results leave, however, a natural gap. The whole space analysis
in \cite{de2026existence} relies on the homogeneity of the power nonlinearity
and is restricted to positive Kirchhoff parameters, whereas the negative
parameter regime in \cite{SilvaSousaSantosYang2023} is developed in a bounded
domain and under a sublinear Brezis--Oswald structure. It is therefore natural
to ask whether one can simultaneously treat the whole space, an indefinite
weight, a genuinely nonhomogeneous superlinear nonlinearity, and both signs of
the Kirchhoff parameter.

The purpose of the present paper is to address this question for
\begin{equation}\label{P}
-\left(
1+\lambda\int_{\mathbb R^3}|\nabla u|^2\,dx
\right)\Delta u
=
h(x)f(u)
\qquad\text{in }\mathbb R^3,
\end{equation}
where $u\in D^{1,2}(\mathbb R^3)$ and $\lambda\in\mathbb R$. We are
particularly interested in indefinite weights $h$, although the arguments are
formulated under assumptions that do not require $h$ to change sign. Throughout
the paper, we assume
\begin{itemize}
\item[$(F_1)$] $f\in C(\mathbb R,\mathbb R)$ and $sf(s)>0$ for every $s\neq0$;
\item[$(F_2)$] there exist $a>0$ and $p\in(2,4)$ such that
\[
\lim_{s\to0}\frac{f(s)}{|s|^{p-2}s}=a;
\]
\item[$(F_3)$] there exist $b>0$ and $q\in(2,4)$ such that
\[
\lim_{|s|\to\infty}\frac{f(s)}{|s|^{q-2}s}=b;
\]
\item[$(H_1)$]
\[
h\in L^{6/(6-p)}(\mathbb R^3)\cap L^{6/(6-q)}(\mathbb R^3);
\]
\item[$(H_2)$] $h\in C(\mathbb R^3)$ and $h(x_0)>0$ for some
$x_0\in\mathbb R^3$.
\end{itemize}
No ordering between $p$ and $q$ is assumed. Thus the nonlinearity is allowed
to be genuinely nonhomogeneous, and our framework includes the regimes
$p<q$, $p>q$ and $p=q$. The following examples illustrate the flexibility
of these assumptions beyond homogeneous nonlinearities and finite sums of
powers.

\begin{remark}[Examples of nonhomogeneous nonlinearities]\label{rem:examples}
Typical examples are
\[
\begin{gathered}
f_1(s)=s|s|(1+s^2)^{1/8},\qquad
f_2(s)=s|s|(1+s^2)^{-1/8},\\
\mbox{and}\qquad f_3(s)=s|s|\left(1+\frac{s^2}{2(1+s^2)}\right).
\end{gathered}
\]
They satisfy $(F_1)$--$(F_3)$ with, respectively,
\[
(p,q,a,b)=\left(3,\frac{13}{4},1,1\right),
\qquad
\left(3,\frac{11}{4},1,1\right),
\qquad
\left(3,3,1,\frac32\right).
\]
In particular, the first two examples exhibit different effective powers at zero and at infinity, while the third shows that genuine nonhomogeneity may also occur when $p=q$, through different asymptotic coefficients.
\end{remark}

The assumptions on the weight are also compatible with genuinely indefinite
coefficients, as illustrated by the following example.

\begin{remark}[An indefinite weight]\label{rem:weight-example}
A model sign-changing weight satisfying $(H_1)$--$(H_2)$ for every
$2<p,q<4$ is
\[
h(x)=(1-|x|^2)e^{-|x|^2},
\qquad x\in\mathbb R^3.
\]
Indeed, $h\in C^\infty(\mathbb R^3)\cap L^r(\mathbb R^3)$ for every
$1\le r\le\infty$, while $h>0$ in $B_1(0)$ and $h<0$ in
$\mathbb R^3\setminus\overline{B_1(0)}$.
\end{remark}

We now introduce the variational framework associated with \eqref{P}.
We endow $D^{1,2}(\mathbb R^3)$ with the norm
\[
\|u\|:=\left(\int_{\mathbb R^3}|\nabla u|^2\,dx\right)^{1/2}
\]
and set
\[
F(s):=\int_0^s f(t)\,dt.
\]
The energy functional associated with \eqref{P} is
\begin{align}\label{eq:functional}
\Phi_\lambda(u)=\frac12\|u\|^2+\frac{\lambda}{4}\|u\|^4-\int_{\mathbb R^3}h(x)F(u)\,dx.
\end{align}
By $(F_1)$--$(F_3)$, $(H_1)$, H\"older's inequality and the continuous Sobolev embedding, $\Phi_\lambda$ is well defined and belongs to $C^1(D^{1,2}(\mathbb R^3),\mathbb R)$. Its critical points are precisely the weak solutions of problem~\eqref{P}.

The variational analysis of this functional presents three main difficulties.
First, the loss of homogeneity prevents us from using the explicit fibering
representations available in the power case, and the corresponding geometry
has to be recovered from global growth estimates and asymptotic information
on $f$. A second difficulty comes from the unbounded domain: the embedding $D^{1,2}(\mathbb R^3)\hookrightarrow L^6(\mathbb R^3)$ is not compact. We overcome this difficulty through the integrability of the weight, which yields compactness for the weighted nonlinear terms. Finally, the case $\lambda<0$ introduces a third and independent obstruction, since the Kirchhoff coefficient
\[
1+\lambda\|u\|^2
\]
may vanish. This produces an exceptional compactness level and requires a
different treatment from the positive parameter case.
Our first main result concerns the negative Kirchhoff regime.

\begin{theorem}\label{thm:intro-negative}
Assume $(F_1)$--$(F_3)$ and $(H_1)$--$(H_2)$. For every $\lambda<0$, problem \eqref{P} admits a nontrivial mountain-pass
solution $u_\lambda\in D^{1,2}(\mathbb R^3)$ satisfying
\[
0<\Phi_\lambda(u_\lambda)=c_\lambda<-\frac{1}{4\lambda}.
\]
Moreover, as $\lambda\to-\infty$,
\[
u_\lambda\longrightarrow0
~~\mbox{in} ~~D^{1,2}(\mathbb R^3),~~-\lambda\|u_\lambda\|^2\longrightarrow1,~~
\mbox{and}~~-\lambda c_\lambda\longrightarrow\frac14.
\]
In particular, $c_\lambda\to0$ as $\lambda\to-\infty$.
\end{theorem}

The estimate
\[
c_\lambda<-\frac{1}{4\lambda}
\]
is closely related to the degeneracy of the Kirchhoff coefficient. Indeed,
for $\lambda<0$ the level
\[
c_*=-\frac{1}{4\lambda}
\]
is precisely the exceptional level at which compactness may fail. Thus the
mountain-pass solution is obtained strictly below this threshold. The
asymptotic relation
\[
-\lambda\|u_\lambda\|^2\to1
\]
shows, moreover, that the solutions vanish while approaching the natural
degeneracy scale of the Kirchhoff operator. In contrast with
\cite{SilvaSousaSantosYang2023}, where negative parameters are treated only
near $\lambda=0$ in a bounded domain sublinear problem, here the whole negative
half-line is considered and the opposite limit $\lambda\to-\infty$ is
described.

For positive parameters the variational picture is governed by two nonlinear
Rayleigh quotients,
\[
\mathcal R_0(u)= \frac{4\displaystyle\int_{\mathbb R^3}h(x)F(u)\,dx-2\|u\|^2}{\|u\|^4}, \qquad \mathcal R_1(u)
= \frac{\displaystyle\int_{\mathbb R^3}h(x)f(u)u\,dx-\|u\|^2
}{\|u\|^4}.
\]
We define
\[
\lambda_0^*=\sup_{u\neq0}\mathcal R_0(u),\qquad\lambda^*=\sup_{u\neq0}\mathcal R_1(u).
\]
The corresponding result extends the extremal parameter mechanism of
\cite{Silva2019,de2026existence} to the present nonhomogeneous setting.

\begin{theorem}\label{thm:intro-positive}
Assume $(F_1)$--$(F_3)$ and $(H_1)$--$(H_2)$. Then there exist
parameters $0<\lambda_0^*<\lambda^*<\infty$ and $\varepsilon>0$ such that:
\begin{enumerate}[label=\roman*)]
\item For each $\lambda\in(0,\lambda_0^*+\varepsilon)$, problem~\eqref{P}
admits a nontrivial solution $v_\lambda$. Moreover, $v_\lambda$ is a
global minimizer of $\Phi_\lambda$ for $0<\lambda\le\lambda_0^*$ and a
local minimizer for $\lambda\in(\lambda_0^*,\lambda_0^*+\varepsilon)$.
Its energy satisfies $\Phi_\lambda(v_\lambda)<0$ if $0<\lambda<\lambda_0^*$ and $\Phi_{\lambda_0^*}(v_{\lambda_0^*})=0$, and
$\Phi_\lambda(v_\lambda)>0$ if $\lambda\in(\lambda_0^*,\lambda_0^*+\varepsilon)$.

\item For each $\lambda\in(0,\lambda_0^*+\varepsilon)$, problem~\eqref{P}
admits a second nontrivial solution $w_\lambda$ of mountain-pass type.
Furthermore, $\Phi_\lambda(w_\lambda)>0$ and $\Phi_\lambda(v_\lambda)<\Phi_\lambda(w_\lambda)$.

\item If $\lambda>\lambda_0^*$, then $\Phi_\lambda(u)>0$ for every $u\neq0$, and hence the origin is the unique global minimizer of $\Phi_\lambda$.

\item If $\lambda>\lambda^*$, then problem~\eqref{P} has no nontrivial
solution.
\end{enumerate}
\end{theorem}
In the present problem, $\lambda_0^*$ marks the transition in the minimizing
branch: $v_\lambda$ is a negative-energy global minimizer for
$0<\lambda<\lambda_0^*$, a nontrivial zero-energy global minimizer at
$\lambda=\lambda_0^*$, and persists as a positive-energy local minimizer for
$\lambda$ slightly above $\lambda_0^*$. The parameter $\lambda^*$ gives an
upper threshold for the existence of nontrivial solutions, since problem
\eqref{P} has no nontrivial solution for $\lambda>\lambda^*$. 

It is then natural to ask whether $\lambda^*$ is the largest parameter
for which problem~\eqref{P} admits a nontrivial solution. To this end, set
\[
\begin{gathered}
\mathcal S:=\bigl\{\lambda>0:\text{ problem~\eqref{P} admits a nontrivial
weak solution}\bigr\},\\
\lambda_{\max}:=\sup\mathcal S.
\end{gathered}
\]
Write $\mathcal N_\lambda=\{v\ne0:\mathcal R_1(v)=\lambda\}$ for the
Nehari set. We shall use the following additional assumption on $f$.
\begin{itemize}
\item[$(F_{\mathrm{nh}})$] $f\in C^1(\mathbb R\setminus\{0\})$ and, for
each $\theta\in(1,3)$, the set
$\{s\ne0:sf'(s)=\theta f(s)\}$ has empty interior.
\end{itemize}
On any open interval contained in either half-line, the identity
$sf'(s)=\theta f(s)$ holds precisely when $f(s)=c|s|^{\theta-1}s$ there
for some $c>0$.

\begin{theorem}\label{thm:largest-solution-parameter}
Assume $(F_1)$--$(F_3)$ and $(H_1)$--$(H_2)$. Then $\mathcal S$ is
relatively closed in $(0,\infty)$, $\lambda_{\max}\in\mathcal S$, and
\[
\lambda_0^*<\lambda_{\max}\leq\lambda^*.
\]
If, in addition, $(F_{\mathrm{nh}})$ holds, then $\lambda_{\max}<\lambda^*$.
In this case, for every $\lambda\in(\lambda_{\max},\lambda^*]$, the
Nehari set $\mathcal N_\lambda$ is nonempty and $u=0$ is the only weak
solution of problem~\eqref{P}.
\end{theorem}

The three nonlinearities in Remark~\ref{rem:examples} satisfy
$(F_{\mathrm{nh}})$. Indeed, setting $z=s^2$, we obtain, respectively,
\[
\begin{gathered}
\frac{sf_1'(s)}{f_1(s)}=2+\frac{z}{4(1+z)},\qquad
\frac{sf_2'(s)}{f_2(s)}=2-\frac{z}{4(1+z)},\\[3pt]
\frac{sf_3'(s)}{f_3(s)}=2+\frac{2z}{(1+z)(2+3z)}.
\end{gathered}
\]
Each expression is a nonconstant rational function of $z>0$.
Thus the strict inequality holds for all three examples, including the
case $p=q$. Remark~\ref{rem:gap-counterexample} gives an example with
$p\ne q$ for which $\lambda_{\max}=\lambda^*$.

The passage to $\lambda=0$ removes the quartic Kirchhoff term and leads to the
indefinite semilinear problem
\[
-\Delta u=h(x)f(u)
\qquad\text{in }\mathbb R^3.
\]
At this value of the parameter, the boundedness of Palais--Smale sequences can
no longer be obtained from the sign of the Kirchhoff term. This difficulty is
closely related to the one treated by Costa and Tehrani
\cite{CostaTehrani2001} for indefinite semilinear problems in $\mathbb R^N$.
Following their approach, for the analysis of the limiting regime we strengthen
$(F_3)$ by assuming
\[
(F_4)\qquad
f(s)=b|s|^{q-2}s+O(|s|^\alpha)
\quad\text{as }|s|\to\infty,
\qquad 0\le\alpha<1,
\]
and we also require
\[
(H_3)\qquad h\in L^{3/2}(\mathbb R^3).
\]
The condition $(F_4)$ is the counterpart, with the coefficient $b$ appearing
in $(F_3)$, of the stronger asymptotic condition used in
\cite{CostaTehrani2001}. In particular, it implies
\[
sf(s)-qF(s)=O(|s|^{\alpha+1})=o(s^2)
\qquad\text{as }|s|\to\infty,
\]
which is the estimate needed to recover the boundedness of Palais--Smale
sequences at the zero parameter.

\begin{theorem}\label{thm:zero-asymptotics}
Assume $(F_1)$--$(F_4)$ and $(H_1)$--$(H_3)$. Then problem~\eqref{P}
with $\lambda=0$ admits a nontrivial mountain-pass solution at the level
$c_0$. Moreover:

\begin{enumerate}[label=\roman*)]
\item If $\lambda_n\to0^-$, then, up to a subsequence, $u_{\lambda_n}\longrightarrow u_0^-$ strongly in $D^{1,2}(\mathbb R^3)$, where $u_0^-\neq0$ is a solution of the zero-parameter problem. Furthermore,
\[
c_\lambda\longrightarrow c_-\in(0,c_0]
\qquad\text{as }\lambda\to0^- \qquad \text{and}\qquad
\Phi_0(u_0^-)=c_-.
\]

\item If $\lambda_n\to0^+$, then, up to a subsequence, $w_{\lambda_n}\longrightarrow u_0^+$ strongly in $D^{1,2}(\mathbb R^3)$,
where $u_0^+$ is a mountain-pass solution of the zero-parameter problem.
Moreover,
\[
c_\lambda\longrightarrow c_0
\qquad\text{as }\lambda\to0^+, \qquad\text{and}\qquad \Phi_0(u_0^+)=c_0.
\]

\item The solutions $v_\lambda$ satisfy
\[
\|v_\lambda\|\longrightarrow\infty
\qquad\text{and}\qquad
\Phi_\lambda(v_\lambda)\longrightarrow-\infty
\quad\text{as }\lambda\to0^+.
\]
\end{enumerate}
\end{theorem}

The present paper brings together and extends three directions developed in the recent literature. Compared with the homogeneous positive-parameter setting of \cite{Silva2019,de2026existence}, we allow a genuinely nonhomogeneous nonlinearity with possibly different asymptotic behaviors at zero and at infinity. At the same time, we treat the whole negative half-line, identify the exceptional Palais--Smale level generated by the possible degeneracy of the Kirchhoff coefficient, and determine the precise asymptotic scale of the corresponding mountain-pass solutions as \(\lambda\to-\infty\). Finally, under additional assumptions, we describe the limiting behavior as \(\lambda\to0^\pm\), revealing a marked contrast between the compact mountain-pass solutions and the positive-parameter minimizing branch, which diverges in norm and energy as \(\lambda\to0^+\).

The paper is organized as follows. In Section~\ref{sec:preliminaries} we develop the variational framework and establish the weighted compactness properties used throughout the paper. Under the additional assumptions $(F_4)$ and $(H_3)$, we also derive the estimates needed to treat the limiting functional $\Phi_0$. In Section~\ref{sec:negative} we study the
regime $\lambda<0$, identify the exceptional Palais--Smale level, and
establish the mountain-pass geometry and the corresponding level estimates.
In Section~\ref{sec:positive} we treat the case $\lambda>0$ through nonlinear
Rayleigh quotients, characterize the extremal parameters $\lambda_0^*$ and
$\lambda^*$, and obtain the corresponding minimization, multiplicity and
nonexistence results. In Section~\ref{sec:main-proofs} we complete
the proofs of the main theorems and establish the asymptotic behavior as
$\lambda\to-\infty$ and around the zero parameter. Finally, in Section \ref{sec:concluding-remarks} contains a discussion about our results and some
open problems.

\section{Variational framework and weighted compactness}\label{sec:preliminaries}
In this section we collect the variational and compactness tools used in the
proofs of the main results. We first derive the basic growth estimates and
establish the regularity of the energy functional. We then obtain compactness
properties for the weighted nonlinear terms. Finally, under the additional
assumptions $(F_4)$ and $(H_3)$, we derive the estimates needed to recover the
Palais--Smale condition for the limiting functional $\Phi_0$.
\begin{lemma}\label{lem:growth}
Assume $(F_1)$--$(F_3)$. Then:
\begin{enumerate}
\item[(i)] there exists $C>0$ such that
\[
|f(s)|\le C\bigl(|s|^{p-1}+|s|^{q-1}\bigr),\qquad s\in\mathbb R,
\]
and
\[
0\le F(s)\le C\bigl(|s|^p+|s|^q\bigr),\qquad s\in\mathbb R;
\]
\item[(ii)]
\[
\lim_{s\to0}\frac{F(s)}{|s|^p}=\frac ap, \qquad
\lim_{|s|\to\infty}\frac{F(s)}{|s|^q}=\frac bq;
\]
\item[(iii)] there exist $\rho_0,c_0>0$ such that
\[
F(s)\ge c_0|s|^p,\qquad |s|\le\rho_0.
\]
\end{enumerate}
\end{lemma}

\begin{proof}
The conclusions follow directly from $(F_1)$--$(F_3)$, by the asymptotic
behavior of $f$ at zero and at infinity, together with continuity and integration.
\end{proof}

\begin{lemma}\label{lem:defect-homogeneity}
Assume $(F_1)$--$(F_4)$. Then there exists $C>0$ such that
\[
|sf(s)-qF(s)|\le C|s|^2, \qquad s\in\mathbb R.
\]
\end{lemma}

\begin{proof}
Set
\[
D_q(s):=sf(s)-qF(s).
\]
By $(F_4)$,
\[
f(s)=b|s|^{q-2}s+O(|s|^\alpha)\qquad\text{as }|s|\to\infty,
\]
for some $0\le\alpha<1$. Hence,
\[
F(s)=\frac{b}{q}|s|^q+O(|s|^{\alpha+1}),
\]
and therefore
\[
D_q(s)=O(|s|^{\alpha+1})\qquad\text{as }|s|\to\infty.
\]
Since $\alpha+1<2$, it follows that
\[
\frac{D_q(s)}{s^2}\longrightarrow0 \qquad\text{as }|s|\to\infty.
\]

On the other hand, by $(F_2)$,
\[
f(s)s=a|s|^p+o(|s|^p)
\]
and
\[
F(s)=\frac{a}{p}|s|^p+o(|s|^p) \qquad\text{as }s\to0.
\]
Thus,
\[
D_q(s) = a\left(1-\frac{q}{p}\right)|s|^p+o(|s|^p),
\]
and, since $p>2$,
\[
\frac{D_q(s)}{s^2}\longrightarrow0
\qquad\text{as }s\to0.
\]
The function $D_q(s)/s^2$ is bounded on every compact subset of $\mathbb R\setminus\{0\}$. Combining these facts yields
\[
|D_q(s)|\le C|s|^2
\]
for every $s\in\mathbb R$.
\end{proof}

\begin{lemma}\label{lem:weighted-L2-compact}
Assume $(H_3)$. If $u_n\rightharpoonup u
~~\text{in }D^{1,2}(\mathbb R^3)$, then
\[
\int_{\mathbb R^3}
|h(x)|\,|u_n-u|^2\,dx
\longrightarrow0.
\]
\end{lemma}

\begin{proof}
Since $h\in L^{3/2}(\mathbb R^3)$, choose
$h_k\in C_c^\infty(\mathbb R^3)$ such that
\[
\||h|-h_k\|_{3/2}\longrightarrow0.
\]
Set $w_n=u_n-u$. The sequence $(w_n)$ is bounded in
$D^{1,2}(\mathbb R^3)$ and hence in $L^6(\mathbb R^3)$.

For every fixed $k$, the compact local Sobolev embedding gives
\[
w_n\longrightarrow0
\qquad\text{in }L^2(\operatorname{supp}h_k),
\]
and consequently
\[
\int_{\mathbb R^3}h_k|w_n|^2\,dx\longrightarrow0.
\]
Moreover,
\[
\begin{aligned}
\left|
\int_{\mathbb R^3}(|h|-h_k)|w_n|^2\,dx
\right|
&\le
\||h|-h_k\|_{3/2}\|w_n\|_6^2 \le C\||h|-h_k\|_{3/2}.
\end{aligned}
\]
Taking first $n\to\infty$ and then $k\to\infty$ proves the result.
\end{proof}

\begin{lemma}\label{lem:mp-functional}
Assume $(F_1)$--$(F_3)$ and $(H_1)$. Then $\Phi_\lambda$ defined by~\eqref{eq:functional} belongs to $C^1(D^{1,2}(\mathbb R^3),\mathbb R)$ and
\begin{equation}\label{eq:mp-derivative}
\langle\Phi_\lambda'(u),v\rangle
=\bigl(1+\lambda\|u\|^2\bigr)
\int_{\mathbb R^3}\nabla u\cdot\nabla v\,dx
-\int_{\mathbb R^3}h(x)f(u)v\,dx.
\end{equation}
Moreover, for some $C>0$,
\begin{equation}\label{eq:mp-weighted-bound}
\left|\int_{\mathbb R^3}h(x)F(u)\,dx\right|
\le C\bigl(\|u\|^p+\|u\|^q\bigr),
\qquad u\in D^{1,2}(\mathbb R^3).
\end{equation}
\end{lemma}

\begin{proof}
By Lemma~\ref{lem:growth}, H\"older's inequality and the continuous Sobolev embedding, $\Phi_\lambda$ is well defined. Its $C^1$-regularity and \eqref{eq:mp-derivative} follow by direct computation.
\end{proof}

\begin{lemma}\label{lem:mp-compact-nonlinearity}
Assume $(F_1)$--$(F_3)$ and $(H_1)$. If $u_n\rightharpoonup u$ in
$D^{1,2}(\mathbb R^3)$, then
\begin{equation}\label{eq:mp-compact-F}
\int_{\mathbb R^3}h(x)F(u_n)\,dx
\longrightarrow\int_{\mathbb R^3}h(x)F(u)\,dx
\end{equation}
and
\begin{equation}\label{eq:mp-compact-f}
\int_{\mathbb R^3}h(x)f(u_n)(u_n-u)\,dx\longrightarrow0.
\end{equation}
In addition, for every fixed $v\in D^{1,2}(\mathbb R^3)$,
\begin{equation}\label{eq:mp-compact-fixed-test}
\int_{\mathbb R^3}h(x)f(u_n)v\,dx
\longrightarrow\int_{\mathbb R^3}h(x)f(u)v\,dx.
\end{equation}
\end{lemma}

\begin{proof}
Set
\[
\sigma_p=\frac{6}{6-p},
\qquad
\sigma_q=\frac{6}{6-q}.
\]
Since $h\in L^{\sigma_p}(\mathbb R^3)\cap L^{\sigma_q}(\mathbb R^3)$,
by the density of $C_c^\infty(\mathbb R^3)$ in
$L^{\sigma_p}(\mathbb R^3)\cap L^{\sigma_q}(\mathbb R^3)$, endowed
with the norm $\|\cdot\|_{\sigma_p}+\|\cdot\|_{\sigma_q}$, there
exists a sequence $(h_k)\subset C_c^\infty(\mathbb R^3)$
such that
\begin{equation}\label{eq:mp-weight-approximation}
\|h-h_k\|_{\sigma_p}+\|h-h_k\|_{\sigma_q}\longrightarrow0.
\end{equation}

Since $u_n\rightharpoonup u$ in $D^{1,2}(\mathbb R^3)$,
the sequence $(u_n)$ is bounded in $L^6(\mathbb R^3)$. Moreover, by the compact Sobolev embeddings,
\[
u_n\longrightarrow u \quad\mbox{in }L^p(B_R)\cap L^q(B_R)
\]
for every $R>0$.

We first claim that
\begin{equation}\label{eq:mp-compact-f-proof}
\int_{\mathbb R^3}h(x)f(u_n)(u_n-u)\,dx \longrightarrow0.
\end{equation}
Indeed, for each fixed $k$, choose $R_k>0$ such that
$\operatorname{supp}(h_k)\subset B_{R_k}$.
By Lemma~\ref{lem:growth} and the local strong convergence,
\[
\begin{aligned}
&\left| \int_{\mathbb R^3}h_k(x)f(u_n)(u_n-u)\,dx\right|\le C\|h_k\|_\infty\Bigl(
\|u_n\|_{L^p(B_{R_k})}^{p-1}\|u_n-u\|_{L^p(B_{R_k})}\\
&\hspace{42mm}+\|u_n\|_{L^q(B_{R_k})}^{q-1}\|u_n-u\|_{L^q(B_{R_k})}\Bigr)\longrightarrow0.
\end{aligned}
\]

On the other hand, by H\"older's inequality and the Sobolev embedding we have
\[
\begin{aligned}
&\left|\int_{\mathbb R^3} (h-h_k)f(u_n)(u_n-u)\,dx
\right|\\
&\quad\le C \left( \|h-h_k\|_{\sigma_p}\|u_n\|_6^{p-1} + \|h-h_k\|_{\sigma_q}\|u_n\|_6^{q-1}
\right) \|u_n-u\|_6\\
&\quad\le C\left(\|h-h_k\|_{\sigma_p}+\|h-h_k\|_{\sigma_q}\right),
\end{aligned}
\]
where $C>0$ is independent of $n$ and $k$.
Consequently,
\[
\limsup_{n\to\infty}
\left|
\int_{\mathbb R^3}hf(u_n)(u_n-u)\,dx
\right|
\le
C\left(\|h-h_k\|_{\sigma_p}+\|h-h_k\|_{\sigma_q}\right).
\]
Letting $k\to\infty$ proves
\eqref{eq:mp-compact-f-proof}.

Next, by Lemma~\ref{lem:growth} we obtain
\[
\left|
\int_{\mathbb R^3}(h-h_k)F(u_n)\,dx\right|\le C\left(\|h-h_k\|_{\sigma_p}+\|h-h_k\|_{\sigma_q}\right).
\]
The same estimate holds with $u$ in place of $u_n$.
Furthermore, by the continuity and growth of $F$,
the local strong convergence yields
\[
\int_{\mathbb R^3}h_kF(u_n)\,dx
\longrightarrow
\int_{\mathbb R^3}h_kF(u)\,dx
\]
for every fixed $k$. Passing first to the limit
as $n\to\infty$ and then as $k\to\infty$, we conclude
that
\[
\int_{\mathbb R^3}hF(u_n)\,dx
\longrightarrow
\int_{\mathbb R^3}hF(u)\,dx.
\]

Finally, let $v\in D^{1,2}(\mathbb R^3)$ be fixed.
By the continuity of $f$, its growth condition,
and the local strong convergence of $(u_n)$,
we have
\[
\int_{\mathbb R^3}h_kf(u_n)v\,dx
\longrightarrow
\int_{\mathbb R^3}h_kf(u)v\,dx
\]
for every fixed $k$.
Moreover,
\[
\begin{aligned}
&\left|
\int_{\mathbb R^3}
(h-h_k)\bigl(f(u_n)-f(u)\bigr)v\,dx\right|\le C\left(\|h-h_k\|_{\sigma_p}+\|h-h_k\|_{\sigma_q}\right)\|v\|_6,
\end{aligned}
\]
where the boundedness of $(u_n)$ in $L^6(\mathbb R^3)$
has been used.

We conclude from
\eqref{eq:mp-weight-approximation} that
\[
\int_{\mathbb R^3}hf(u_n)v\,dx
\longrightarrow
\int_{\mathbb R^3}hf(u)v\,dx.
\]
This ends the proof.
\end{proof}

\begin{lemma}\label{lem:zero-blowup-scale}
Assume $(F_1)$--$(F_4)$ and $(H_1)$--$(H_3)$. Let $\lambda_n\to0$ and
let $(u_n)\subset D^{1,2}(\mathbb R^3)$ satisfy
\[
\sup_n|\Phi_{\lambda_n}(u_n)|<\infty
\qquad\text{and}\qquad
\Phi_{\lambda_n}'(u_n)\longrightarrow0
\quad\text{in }(D^{1,2}(\mathbb R^3))'.
\]
If $\|u_n\|\to\infty$, then
\[
\lambda_n\|u_n\|^2\longrightarrow\frac{2(q-2)}{4-q}.
\]
\end{lemma}

\begin{proof}
Set $t_n=\|u_n\|$, $v_n=u_n/t_n$ and
$d_n=\Phi_{\lambda_n}(u_n)$. Then $\|v_n\|=1$ and, up to a subsequence,
$v_n\rightharpoonup v$ in $D^{1,2}(\mathbb R^3)$.

Since $\Phi_{\lambda_n}'(u_n)\to0$ in
$\bigl(D^{1,2}(\mathbb R^3)\bigr)'$, we have
\[
t_n^2+\lambda_nt_n^4-\int_{\mathbb R^3}h(x)f(u_n)u_n\,dx=o(t_n).
\]
On the other hand,
\[
d_n=\frac12t_n^2+\frac{\lambda_n}{4}t_n^4
-\int_{\mathbb R^3}h(x)F(u_n)\,dx.
\]
Hence, writing $D_q(s)=sf(s)-qF(s)$, we obtain
\begin{equation}\label{eq:zero-defect-identity}
\frac1{t_n^2}\int_{\mathbb R^3}h(x)D_q(u_n)\,dx
=
1-\frac q2+\left(1-\frac q4\right)\lambda_nt_n^2
+\frac{qd_n}{t_n^2}+o(1).
\end{equation}

By Lemma~\ref{lem:defect-homogeneity}, $|D_q(s)|\le C|s|^2$. Therefore,
using $(H_3)$ and Sobolev's inequality,
\[
\left|
\frac1{t_n^2}\int_{\mathbb R^3}h(x)D_q(u_n)\,dx
\right|
\le C\int_{\mathbb R^3}|h(x)||v_n|^2\,dx\le C.
\]
Since $(d_n)$ is bounded and $q<4$, equation
\eqref{eq:zero-defect-identity} shows that $(\lambda_nt_n^2)$ is bounded.

We next prove that $hv=0$ a.e. in $\mathbb R^3$. Indeed, for every
$\varphi\in C_c^\infty(\mathbb R^3)$,
\[
(1+\lambda_nt_n^2)t_n
\int_{\mathbb R^3}\nabla v_n\cdot\nabla\varphi\,dx
-
\int_{\mathbb R^3}h(x)f(t_nv_n)\varphi\,dx=o(1).
\]
Dividing by $t_n^{q-1}$ gives
\[
(1+\lambda_nt_n^2)t_n^{2-q}
\int_{\mathbb R^3}\nabla v_n\cdot\nabla\varphi\,dx
-
\int_{\mathbb R^3}
h(x)\frac{f(t_nv_n)}{t_n^{q-1}}\varphi\,dx=o(1).
\]
Since $q>2$ and $(\lambda_nt_n^2)$ is bounded, the first term converges
to zero.

By $(F_4)$, we may write
$f(s)=b|s|^{q-2}s+r(s)$, where
$|r(s)|\le C(1+|s|^\alpha)$ for some $0\le\alpha<1$. Hence
\[
\frac{f(t_nv_n)}{t_n^{q-1}}
=
b|v_n|^{q-2}v_n
+\frac{r(t_nv_n)}{t_n^{q-1}}.
\]
Since $v_n\to v$ in $L^r_{\rm loc}(\mathbb R^3)$ for every $1\le r<6$,
we have
$|v_n|^{q-2}v_n\to|v|^{q-2}v$ in $L^1_{\rm loc}(\mathbb R^3)$.
Moreover, since $\alpha<1<q-1$,
\[
\frac{|r(t_nv_n)|}{t_n^{q-1}}\le C\left(t_n^{1-q}+t_n^{\alpha+1-q}|v_n|^\alpha\right)
\longrightarrow0
\quad\text{in }L^1_{\rm loc}(\mathbb R^3).
\]
Passing to the limit in the preceding identity, and using the local
boundedness of $h$, we obtain
\[
\int_{\mathbb R^3}h(x)|v|^{q-2}v\,\varphi\,dx=0
\qquad\text{for every }\varphi\in C_c^\infty(\mathbb R^3).
\]
Thus $h|v|^{q-2}v=0$ a.e., and consequently $hv=0$ a.e. in
$\mathbb R^3$.

Lemma~\ref{lem:weighted-L2-compact} now yields
\[
\int_{\mathbb R^3}|h(x)||v_n-v|^2\,dx\longrightarrow0.
\]
Since $hv=0$ a.e., it follows that
\[
\int_{\mathbb R^3}|h(x)||v_n|^2\,dx\longrightarrow0.
\]
Using once more $|D_q(s)|\le C|s|^2$, we conclude that
\[
\frac1{t_n^2}\int_{\mathbb R^3}h(x)D_q(u_n)\,dx\longrightarrow0.
\]
Since $(d_n)$ is bounded and $t_n\to\infty$, we also have
$d_n/t_n^2\to0$. Therefore, from \eqref{eq:zero-defect-identity},
\[
\left(1-\frac q4\right)\lambda_nt_n^2
\longrightarrow\frac q2-1.
\]
Since $2<q<4$,
\[
\lambda_n\|u_n\|^2=\lambda_nt_n^2\longrightarrow\frac{2(q-2)}{4-q},
\]
which proves the result.
\end{proof}
\begin{proposition}\label{prop:zero-PS}
Assume $(F_1)$--$(F_4)$ and $(H_1)$--$(H_3)$. Then
$\Phi_0$ satisfies the Palais--Smale condition at every level
$c\in\mathbb R$.
\end{proposition}

\begin{proof}
Let $(u_n)$ be a $(PS)_c$ sequence for $\Phi_0$. We first show that
$(u_n)$ is bounded in $D^{1,2}(\mathbb R^3)$. Otherwise, passing to a
subsequence, we would have $\|u_n\|\to\infty$. Applying
Lemma~\ref{lem:zero-blowup-scale} with $\lambda_n\equiv0$ gives
\[
0=\lambda_n\|u_n\|^2\longrightarrow\frac{2(q-2)}{4-q},
\]
which is impossible since $2<q<4$. Hence $(u_n)$ is bounded.

Passing to a subsequence, let $u_n\rightharpoonup u$ in
$D^{1,2}(\mathbb R^3)$. By \eqref{eq:mp-compact-f}, 
\[
\int_{\mathbb R^3}h(x)f(u_n)(u_n-u)\,dx\longrightarrow0.
\]
Testing $\Phi_0'(u_n)$ against $u_n-u$, we obtain
\[
\int_{\mathbb R^3}\nabla u_n\cdot\nabla(u_n-u)\,dx=o(1).
\]
Since $u_n\rightharpoonup u$, it follows that
$\|u_n-u\|\to0$. Thus $u_n\to u$ strongly in
$D^{1,2}(\mathbb R^3)$, and $\Phi_0$ satisfies the Palais--Smale
condition.
\end{proof}
\section{Variational analysis for \texorpdfstring{$\lambda<0$}{lambda < 0}}\label{sec:negative}

Throughout this section, $\lambda<0$. In this regime, the negative quartic
term makes the functional unbounded from below, while the Kirchhoff
coefficient $1+\lambda\|u\|^2$ may vanish. We first analyze the resulting
compactness obstruction and identify the exceptional Palais--Smale level.

\begin{lemma}\label{lem:mp-bounded}
Assume $(F_1)$--$(F_3)$, $(H_1)$. If $(u_n)\subset D^{1,2}(\mathbb R^3)$
satisfies
\[
\sup_n|\Phi_\lambda(u_n)|<\infty,
\]
then $(u_n)$ is bounded in $D^{1,2}(\mathbb R^3)$. In particular, every $(PS)_c$ sequence is bounded.
\end{lemma}

\begin{proof}
By \eqref{eq:mp-weighted-bound},
\[
\Phi_\lambda(u_n)\le\frac12\|u_n\|^2
+\frac{\lambda}{4}\|u_n\|^4
+C\bigl(\|u_n\|^p+\|u_n\|^q\bigr).
\]
Since $\lambda<0$ and $p,q<4$, the right-hand side tends to $-\infty$
whenever $\|u_n\|\to\infty$, contradicting the boundedness of
$\Phi_\lambda(u_n)$. This ends the proof.
\end{proof}

Set
\begin{equation}\label{eq:mp-critical-level}
c_*=-\frac1{4\lambda}>0.
\end{equation}

\begin{proposition}\label{prop:mp-ps}
Assume $(F_1)$--$(F_3)$, $(H_1)$.
Then $\Phi_\lambda$ satisfies the Palais--Smale condition at every
$c\in\mathbb R\setminus\{c_*\}$.
\end{proposition}

\begin{proof}
Let $(u_n)$ be a $(PS)_c$ sequence with $c\ne c_*$. By
Lemma~\ref{lem:mp-bounded}, we may assume that
$u_n\rightharpoonup u$ in $D^{1,2}(\mathbb R^3)$ and
$\|u_n\|^2\to A\ge0$. Write $M_n=1+\lambda\|u_n\|^2$.
We claim that $\liminf_{n\to\infty}|M_n|>0$. Indeed, otherwise,
up to a subsequence, $M_n\to0$, and hence $A=-1/\lambda$.
Since $\Phi_\lambda'(u_n)\to0$, we obtain, for every
$v\in C_c^\infty(\mathbb R^3)$,
\[
\int_{\mathbb R^3}h(x)f(u)v\,dx
=\lim_{n\to\infty}\int_{\mathbb R^3}h(x)f(u_n)v\,dx=0,
\]
where we have used Lemma~\ref{lem:mp-compact-nonlinearity}.
Consequently, $hf(u)=0$ a.e. in $\mathbb R^3$. By $(F_1)$, the only zero of $f$ is the origin.
Hence, for almost every $x$ such that $h(x)\neq0$,
we have $u(x)=0$, and thus $F(u(x))=F(0)=0$.
Since the product $h(x)F(u(x))$ also vanishes
where $h(x)=0$, we conclude that
\[
h(x)F(u(x))=0
\quad\text{for a.e. }x\in\mathbb R^3.
\]
Therefore, by \eqref{eq:mp-compact-F},
\[
\int_{\mathbb R^3}h(x)F(u_n)\,dx
\longrightarrow
\int_{\mathbb R^3}h(x)F(u)\,dx=0
\]
whence it follows
\[
 c=\lim_{n\to\infty}\Phi_\lambda(u_n)
 =\frac12\left(-\frac1\lambda\right)
 +\frac\lambda4\left(-\frac1\lambda\right)^2
 =c_*,
\]
a contradiction. Thus, $|M_n|\ge\delta>0$ for all sufficiently large $n$.

Testing $\Phi_\lambda'(u_n)$ against $u_n-u$ and using
\eqref{eq:mp-compact-f}, we find
\[
M_n\int_{\mathbb R^3}\nabla u_n\cdot\nabla(u_n-u)\,dx=o(1).
\]
By weak convergence, the integral on the left equals $\|u_n-u\|^2+o(1)$. Since $(M_n)$ is bounded and $|M_n|\ge\delta$, it follows that $\|u_n-u\|\to0$.
This ends the proof.
\end{proof}

\begin{lemma}\label{lem:mp-geometry}
Assume $(F_1)$--$(F_3)$, $(H_1)$, $(H_2)$.
Then there exist $\rho,\alpha>0$ and $e\in D^{1,2}(\mathbb R^3)$ such that
\[
\Phi_\lambda(u)\ge\alpha\quad\mbox{if }\|u\|=\rho,
\qquad \|e\|>\rho,\quad\Phi_\lambda(e)<0.
\]
Moreover, $e$ can be chosen so that
\begin{equation}\label{eq:mp-path-upper-bound}
\max_{t\in[0,1]}\Phi_\lambda(te)<c_*.
\end{equation}
\end{lemma}

\begin{proof}
By \eqref{eq:mp-weighted-bound},
\[
\Phi_\lambda(u)\ge\frac12\|u\|^2
+\frac\lambda4\|u\|^4-C(\|u\|^p+\|u\|^q).
\]
Since $p,q>2$, there exist $\rho,\alpha>0$ such that
$\Phi_\lambda(u)\ge\alpha$ whenever $\|u\|=\rho$.
By $(H_2)$, choose a nonempty open set $U$ on which $h>0$ and
$0\ne v\in C_c^\infty(U)$. Assumption $(F_1)$ gives $F(s)>0$
for $s\ne0$. Hence, for every $t>0$,
\[
\Phi_\lambda(tv)
<\frac{t^2}{2}\|v\|^2+\frac{\lambda t^4}{4}\|v\|^4
\le-\frac1{4\lambda}=c_*.
\]
Since $p,q<4$ and $\lambda<0$, we also have
$\Phi_\lambda(tv)\to-\infty$ as $t\to\infty$.
Take $T>0$ such that $e=Tv$ satisfies $\|e\|>\rho$
and $\Phi_\lambda(e)<0$. The preceding strict inequality,
together with $\Phi_\lambda(0)=0<c_*$ and the continuity of
$t\mapsto\Phi_\lambda(te)$ on $[0,1]$, yields
\eqref{eq:mp-path-upper-bound}.
\end{proof}

\begin{proposition}\label{prop:negative-mp-level}
Assume $(F_1)$--$(F_3)$, $(H_1)$, $(H_2)$ . Then $\Phi_\lambda$ has the mountain-pass geometry and its mountain-pass level
$c_\lambda$ satisfies
\[
0<c_\lambda<-\frac1{4\lambda}.
\]
\end{proposition}

\begin{proof}
By Lemma~\ref{lem:mp-geometry}, the functional $\Phi_\lambda$
has the mountain pass geometry. Thus, setting
\[
\Gamma=\{\gamma\in C([0,1],D^{1,2}(\mathbb R^3)):
\gamma(0)=0,\ \gamma(1)=e\},
\]
\[
c_\lambda
=\inf_{\gamma\in\Gamma}\max_{t\in[0,1]}
\Phi_\lambda(\gamma(t)).
\]
we obtain $c_\lambda\ge\alpha>0$. Moreover, taking the path
$\gamma_0(t)=te$ constructed in Lemma~\ref{lem:mp-geometry},
we have
\[
c_\lambda\le\max_{t\in[0,1]}\Phi_\lambda(\gamma_0(t))
<-\frac1{4\lambda}.
\]
This ends the proof.
\end{proof}

\section{Extremal parameters and variational structure for
\texorpdfstring{$\lambda>0$}{lambda > 0}}
\label{sec:positive}

For \(\lambda>0\), the quartic Kirchhoff term makes the functional coercive, but the solution structure is governed by two distinct variational thresholds. The first one, \(\lambda_0^*\), determines the transition in the global minimizing structure of \(\Phi_\lambda\), whereas the second one, \(\lambda^*\), is the extremal parameter associated with the nonemptiness of the Nehari set and provides an upper threshold for the existence of nontrivial solutions. We shall prove that
\[
0<\lambda_0^*<\lambda^*,
\]
and that these two parameters separate different regimes of existence, multiplicity, and nonexistence. In particular, the global minimum has negative energy below \(\lambda_0^*\) and becomes zero at \(\lambda_0^*\), whereas the Nehari set is empty, and consequently no nontrivial solution exists, for \(\lambda>\lambda^*\).

To describe these thresholds variationally, for every
$u\in D^{1,2}(\mathbb R^3)\setminus\{0\}$ we consider the nonlinear Rayleigh
quotients
\[
\mathcal R_0(u)
=
\frac{
4\displaystyle\int_{\mathbb R^3}h(x)F(u)\,dx
-2\|u\|^2
}{
\|u\|^4
}
\]
and
\[
\mathcal R_1(u)
=
\frac{
\displaystyle\int_{\mathbb R^3}h(x)f(u)u\,dx
-\|u\|^2
}{
\|u\|^4
}.
\]
Accordingly, we define
\begin{equation}\label{eq:extremal-parameters}
\lambda_0^*=\sup_{u\neq0}\mathcal R_0(u),\qquad \lambda^*=\sup_{u\neq0} \mathcal R_1(u).
\end{equation}

Notice that
\begin{equation}\label{eq:energy-rayleigh}
\Phi_\lambda(u)=\frac{\|u\|^4}{4}\bigl(\lambda-\mathcal R_0(u)\bigr)
\end{equation}
and
\begin{equation}\label{eq:nehari-rayleigh}
\langle\Phi_\lambda'(u),u\rangle = \|u\|^4 \bigl(\lambda-\mathcal R_1(u)\bigr).
\end{equation}

\begin{lemma}\label{lem:extremal-attainment}
Assume $(F_1)$--$(F_3)$ and $(H_1)$, $(H_2)$. Then the parameters $\lambda_0^*$ and $\lambda^*$ are positive, finite and attained. More precisely, there exist $u_0,u_1\in D^{1,2}(\mathbb R^3)\setminus\{0\}$ such that
\[
\mathcal R_0(u_0)=\lambda_0^*,\qquad \mathcal R_1(u_1)=\lambda^*.
\]
Moreover, every maximizing sequence for either quotient admits a strongly convergent subsequence in $D^{1,2}(\mathbb R^3)$.
\end{lemma}

\begin{proof}
By Lemma~\ref{lem:growth} and $(H_1)$, H\"older's inequality
and the Sobolev embedding yield
\begin{equation}\label{eq:rayleigh-growth}
\left|
\int_{\mathbb R^3}h(x)F(u)\,dx
\right|
+
\left|
\int_{\mathbb R^3}h(x)f(u)u\,dx
\right|
\le
C\left(
\|u\|^p+\|u\|^q
\right).
\end{equation}
Consequently,
\[
\mathcal R_0(u)
\le
-\frac{2}{\|u\|^2}
+
C\left(
\|u\|^{p-4}
+
\|u\|^{q-4}
\right)
\]
and
\[
\mathcal R_1(u)
\le
-\frac{1}{\|u\|^2}
+
C\left(
\|u\|^{p-4}
+
\|u\|^{q-4}
\right).
\]
Since $2<p,q<4$, both quotients tend to
$-\infty$ as $\|u\|\to0$ and are
bounded from above. Moreover,
\[
\limsup_{\|u\|\to\infty}
\mathcal R_0(u)\le0,
\qquad
\limsup_{\|u\|\to\infty}
\mathcal R_1(u)\le0.
\]

We claim that $\lambda_0^*$ and $\lambda^*$
are positive. By $(H_2)$, choose  $0\neq\varphi\in C_c^\infty(\{h>0\})$, such that $\varphi\ge0$. It follows from $(F_3)$ that
\[
\lim_{t\to\infty} \frac1{t^q} \int_{\mathbb R^3}h(x)f(t\varphi)t\varphi\,dx
= b\int_{\mathbb R^3}h(x)|\varphi|^q\,dx>0
\]
and
\[
\lim_{t\to\infty} \frac1{t^q}\int_{\mathbb R^3}h(x)F(t\varphi)\,dx
=
\frac bq \int_{\mathbb R^3}h(x)|\varphi|^q\,dx>0.
\]
Since $q>2$, we conclude that
\[
\mathcal R_0(t\varphi)>0,
\qquad
\mathcal R_1(t\varphi)>0
\]
for all sufficiently large $t$. Therefore, $0<\lambda_0^*,\lambda^*<\infty$.
We next prove that $\lambda^*$ is attained. Let $(u_n)$ be a maximizing sequence, that is,
\[
\mathcal R_1(u_n)\longrightarrow\lambda^*>0.
\]
Suppose that $(u_n)$ is unbounded, then, up to a subsequence,
$\|u_n\|\to\infty$, and therefore
\[
\limsup_{n\to\infty}\mathcal R_1(u_n)\le0,
\]
contradicting $\mathcal R_1(u_n)\to\lambda^*>0$. Hence $(u_n)$ is bounded
in $D^{1,2}(\mathbb R^3)$ and $\|u_n\|^2$ converges to a strictly positive limit.

By Lemma~\ref{lem:mp-compact-nonlinearity},
\[
\int_{\mathbb R^3}h(x)f(u_n)u_n\,dx
\longrightarrow
\int_{\mathbb R^3}h(x)f(u)u\,dx.
\]
Since
\[
\int_{\mathbb R^3}h(x)f(u_n)u_n\,dx
-\|u_n\|^2
=
\mathcal R_1(u_n)\|u_n\|^4,
\]
we obtain
\begin{equation}\label{eq:extremal-limit-one}
\begin{aligned}
\int_{\mathbb R^3}h(x)f(u)u\,dx
-\lim_{n\to\infty}\|u_n\|^2
=
\lambda^*
\lim_{n\to\infty}\|u_n\|^4
>0.
\end{aligned}
\end{equation}
In particular, $u\neq0$.

By weak lower semicontinuity we have $\|u\|^2\le \liminf_{n\to\infty}\|u_n\|^2$. Hence, using \eqref{eq:extremal-limit-one},
\[
\begin{aligned}
\mathcal R_1(u)
&=
\frac{\displaystyle\int_{\mathbb R^3}h(x)f(u)u\,dx-\|u\|^2}{\|u\|^4}\\
&\ge
\frac{\displaystyle\int_{\mathbb R^3}h(x)f(u)u\,dx
-\liminf_{n\to\infty}\|u_n\|^2}
{\displaystyle\liminf_{n\to\infty}\|u_n\|^4}
=\lambda^*.
\end{aligned}
\]
By the definition of $\lambda^*$, we conclude that $\mathcal R_1(u)=\lambda^*$.
Therefore, $u_n\longrightarrow u$ strongly in $D^{1,2}(\mathbb R^3)$.

The attainment of $\lambda_0^*$, as well as the strong convergence of its
maximizing sequences, follows analogously, using the compactness of
\[
u\longmapsto \int_{\mathbb R^3}h(x)F(u)\,dx.
\]
This completes the proof.
\end{proof}

\begin{theorem}\label{thm:extremal-geometry}
Assume $(F_1)$--$(F_3)$ and $(H_1)$, $(H_2)$. Then
the extremal parameters satisfy $0<\lambda_0^*<\lambda^*<\infty.$
Moreover,
\begin{enumerate}
\item[(i)]
If $0<\lambda<\lambda_0^*$, then
$\Phi_\lambda$ possesses a nontrivial
global minimizer of negative energy.

\item[(ii)]
If $\lambda=\lambda_0^*$, then $\Phi_{\lambda_0^*}$ possesses a nontrivial global minimizer $u_0$ of zero energy.

\item[(iii)]
If $\lambda>\lambda_0^*$, then $\Phi_\lambda(u)>0$ for every $u\neq0$.
In particular, the origin is the unique global minimizer.

\item[(iv)]
The Nehari set 
\[
\mathcal N_\lambda = \left\{u\in D^{1,2}(\mathbb R^3)\setminus\{0\}:
\langle\Phi_\lambda'(u),u\rangle=0\right\}
\]
is nonempty for $0<\lambda\le\lambda^*$ and empty for $\lambda>\lambda^*$.
Consequently, problem~\eqref{P} has no nontrivial solution for $\lambda>\lambda^*$.
\end{enumerate}
\end{theorem}
\begin{proof}
By \eqref{eq:energy-rayleigh},
\[
\Phi_\lambda(u)= \frac{\|u\|^4}{4} \bigl(\lambda-\mathcal R_0(u)\bigr),
\qquad u\neq0.
\]
Suppose first that $0<\lambda<\lambda_0^*$. By the definition of $\lambda_0^*$, there exists $v\neq0$ such that $\mathcal R_0(v)>\lambda$. Hence $\Phi_\lambda(v)<0$.

On the other hand, by \eqref{eq:mp-weighted-bound}
\[
\Phi_\lambda(u)\ge\frac12\|u\|^2+\frac{\lambda}{4}\|u\|^4-C\left(\|u\|^p+\|u\|^q\right).
\]
Since $\lambda>0$ and $p,q<4$, the functional is coercive.
Moreover, the weak continuity of 
\[
u\longmapsto \int_{\mathbb R^3}h(x)F(u)\,dx
\]
and the weak lower semicontinuity of the gradient norm imply that
$\Phi_\lambda$ is sequentially weakly lower semicontinuous. By the direct method, its infimum is attained at some $u_\lambda\neq0$, with
\[
\Phi_\lambda(u_\lambda)<0, \qquad \Phi_\lambda'(u_\lambda)=0.
\]
This proves (i).

Now let $\lambda=\lambda_0^*$.
By Lemma~\ref{lem:extremal-attainment}, there exists $u_0\neq0$ such that $\mathcal R_0(u_0)=\lambda_0^*$.
Since $\mathcal R_0(u)\le\lambda_0^*$ for every $u\neq0$, we have $\Phi_{\lambda_0^*}(u)\ge0$ for every $u\in D^{1,2}(\mathbb{R}^3)$.
Moreover,
\[
\Phi_{\lambda_0^*}(u_0)=0.
\]
Thus, $u_0$ is a nontrivial global minimizer and $\Phi_{\lambda_0^*}'(u_0)=0$. This proves (ii).

If $\lambda>\lambda_0^*$, then $\lambda>\mathcal R_0(u)$ for every
$u\neq0$, and hence $\Phi_\lambda(u)>0$. This establishes (iii).

We next consider the Nehari set. By \eqref{eq:nehari-rayleigh},
\[
u\in\mathcal N_\lambda \quad\Longleftrightarrow\quad
\mathcal R_1(u)=\lambda.
\]
Therefore, $\mathcal N_\lambda$ is empty whenever $\lambda>\lambda^*$.

Conversely, let $0<\lambda<\lambda^*$.
There exists $v\neq0$ such that $\mathcal R_1(v)>\lambda$. By \eqref{eq:mp-weighted-bound},
\[
\mathcal R_1(tv)\longrightarrow-\infty
\qquad\text{as }t\to0^+.
\]
The continuity of the fiber
$t\mapsto\mathcal R_1(tv)$ yields
$t_\lambda>0$ such that
\[
\mathcal R_1(t_\lambda v)=\lambda.
\]
Hence $t_\lambda v\in\mathcal N_\lambda$.
For $\lambda=\lambda^*$, the same
conclusion follows from the attainment
of $\lambda^*$.
This proves (iv).

It remains to establish the strict inequality
$\lambda_0^*<\lambda^*$. Let $u_0\neq0$ be the global minimizer
obtained in (ii). Then $\Phi_{\lambda_0^*}(u_0)=0$.
Since $p,q>2$, the origin is a strict
local minimizer, and therefore
\[
\Phi_{\lambda_0^*}(tu_0)>0
\]
for all sufficiently small $t>0$.
As $\Phi_{\lambda_0^*}(u_0)=0$,
the mean value theorem provides
$t_0\in(0,1)$ such that
\[
\frac{d}{dt}\Phi_{\lambda_0^*}(tu_0)
\bigg|_{t=t_0}<0.
\]
Using \eqref{eq:nehari-rayleigh}, we find
\[
\begin{aligned}
\frac{d}{dt}\Phi_{\lambda_0^*}(tu_0)
=\frac1t\langle\Phi_{\lambda_0^*}'(tu_0),tu_0\rangle=t^3\|u_0\|^4
\bigl(\lambda_0^*-\mathcal R_1(tu_0)\bigr).
\end{aligned}
\]
Consequently,
\[
\lambda_0^*<\mathcal R_1(t_0u_0)\le\lambda^*.
\]
This ends the proof.
\end{proof}

\begin{lemma}\label{lem:PS-positive}
Assume $(F_1)$--$(F_3)$ and $(H_1)$. Then, for every $\lambda>0$, the functional $\Phi_\lambda$ satisfies the Palais--Smale condition at every level $c\in\mathbb R$.
\end{lemma}

\begin{proof}
Let $(u_n)$ be a $(PS)_c$ sequence. By \eqref{eq:mp-weighted-bound},
\[
\Phi_\lambda(u_n)
\ge
\frac12\|u_n\|^2
+\frac{\lambda}{4}\|u_n\|^4
-C\left(
\|u_n\|^p
+\|u_n\|^q
\right).
\]
Since $\lambda>0$ and $p,q<4$,
the boundedness of $\Phi_\lambda(u_n)$
implies that $(u_n)$ is bounded in
$D^{1,2}(\mathbb R^3)$.

Passing to a subsequence, we may assume
that $u_n\rightharpoonup u$.
Testing $\Phi_\lambda'(u_n)$ against
$u_n-u$ and using Lemma~\ref{lem:mp-compact-nonlinearity}, we obtain
\[
\left(
1+\lambda\|u_n\|^2
\right)
\int_{\mathbb R^3}
\nabla u_n\cdot\nabla(u_n-u)\,dx=o(1).
\]
Since $u_n\rightharpoonup u$, it follows
\[
\int_{\mathbb R^3}
\nabla u_n\cdot\nabla(u_n-u)\,dx
=
\|\nabla(u_n-u)\|_2^2+o(1).
\]
Therefore,
\[
\left(
1+\lambda\|u_n\|^2
\right)
\|\nabla(u_n-u)\|_2^2=o(1).
\]
Since $1+\lambda\|u_n\|^2\ge1$, we conclude that $u_n\longrightarrow u$ strongly in $D^{1,2}(\mathbb R^3)$. This ends the proof.
\end{proof}

\begin{corollary}\label{cor:positive-multiplicity}
Assume $(F_1)$--$(F_3)$ and $(H_1)$, $(H_2)$. Then
problem~\eqref{P} admits at least two
distinct nontrivial solutions for every
$0<\lambda\le\lambda_0^*$.

More precisely, if $0<\lambda<\lambda_0^*$,
there exist solutions $u_\lambda,w_\lambda$
such that $\Phi_\lambda(u_\lambda)<0< \Phi_\lambda(w_\lambda)$.
For $\lambda=\lambda_0^*$, there exist
solutions $u_0,w_{\lambda_0^*}$ satisfying
\[
\Phi_{\lambda_0^*}(u_0)=0
<
\Phi_{\lambda_0^*}(w_{\lambda_0^*}).
\]
\end{corollary}

\begin{proof}
By Theorem~\ref{thm:extremal-geometry},
there exists a nontrivial global minimizer
$u_\lambda$ satisfying
$\Phi_\lambda(u_\lambda)<0$ when
$0<\lambda<\lambda_0^*$.
For $\lambda=\lambda_0^*$, the same
theorem provides a nontrivial global
minimizer $u_0$ of zero energy.

On the other hand, the growth estimate gives
\[
\Phi_\lambda(u)
\ge
\frac12\|u\|^2
+\frac{\lambda}{4}\|u\|^4
-C\left(
\|u\|^p+\|u\|^q
\right).
\]
Since $p,q>2$, we may choose
$\rho,\alpha>0$ such that
\[
\Phi_\lambda(u)\ge\alpha
\qquad\text{whenever }\|u\|=\rho.
\]
Taking $\rho$ sufficiently small,
we may also ensure that the corresponding
nontrivial global minimizer lies outside
the ball of radius $\rho$.

Since the energy of this minimizer
is nonpositive, the mountain pass
geometry holds. By
Lemma~\ref{lem:PS-positive}, the
Mountain Pass Theorem provides a
nontrivial critical point $w_\lambda$
such that
\[
\Phi_\lambda(w_\lambda)\ge\alpha>0.
\]
The two critical points have different
energy levels and are therefore distinct.
This completes the proof.
\end{proof}

\begin{theorem}\label{thm:local-multiplicity}
Assume $(F_1)$--$(F_3)$ and $(H_1)$, $(H_2)$. Then there exists $\varepsilon>0$ such that, for every $\lambda\in(\lambda_0^*,\lambda_0^*+\varepsilon)$, problem~\eqref{P} admits at least two distinct nontrivial solutions
$u_\lambda,w_\lambda\in D^{1,2}(\mathbb R^3)$. Moreover, $u_\lambda$ is a
local minimizer of $\Phi_\lambda$, whereas $w_\lambda$ is a mountain pass
solution, and
\[
0<\Phi_\lambda(u_\lambda)<\Phi_\lambda(w_\lambda).
\]
\end{theorem}

\begin{proof}
By Lemma~\ref{lem:extremal-attainment}, there exists
$u_0\in D^{1,2}(\mathbb R^3)\setminus\{0\}$ such that $\mathcal R_0(u_0)=\lambda_0^*$. Consequently,
\[
\Phi_{\lambda_0^*}(u_0)=0, \qquad \Phi_{\lambda_0^*}(u)\ge0 \quad\text{for every }u\in D^{1,2}(\mathbb R^3).
\]

By \eqref{eq:mp-weighted-bound}, there exists $C>0$ such that, for every
$\lambda>0$,
\[
\Phi_\lambda(u)
\ge
\frac12\|u\|^2-C\bigl(\|u\|^p+\|u\|^q\bigr).
\]
Since $p,q>2$, we may choose $0<\rho<\|u_0\|$ so small that
\[
\beta_\rho:=\frac12\rho^2-C(\rho^p+\rho^q)>0.
\]
Thus
\begin{equation}\label{eq:local-sphere-barrier}
\Phi_\lambda(u)\ge\beta_\rho
\qquad\text{whenever }\|u\|=\rho,
\quad \lambda>0.
\end{equation}

For every $\lambda>\lambda_0^*$,
\[
\Phi_\lambda(u_0)
=
\frac{\lambda-\lambda_0^*}{4}\|u_0\|^4.
\]
Hence we may choose $\varepsilon>0$ so that $\lambda_0^*+\varepsilon<\lambda^*$ and
\begin{equation}\label{eq:local-small-endpoint}
0<\Phi_\lambda(u_0)<\frac{\beta_\rho}{2},~~\mbox{for every}~~\lambda\in(\lambda_0^*,\lambda_0^*+\varepsilon).
\end{equation}

Fix such a parameter $\lambda$ and define
\[
m_\lambda
:=
\inf_{\substack{u\in D^{1,2}(\mathbb R^3)\\ \|u\|\ge\rho}}
\Phi_\lambda(u).
\]
By the definition of $\lambda_0^*$,
\[
\Phi_\lambda(u)
=
\frac{\|u\|^4}{4}\bigl(\lambda-\mathcal R_0(u)\bigr)
\ge
\frac{\lambda-\lambda_0^*}{4}\|u\|^4,
\qquad u\neq0.
\]
Therefore,
\begin{equation}\label{eq:local-minimum-bounds}
0<
\frac{\lambda-\lambda_0^*}{4}\rho^4
\le m_\lambda
\le\Phi_\lambda(u_0)
<\frac{\beta_\rho}{2}.
\end{equation}

Since $\lambda>0$ and $p,q<4$, the functional $\Phi_\lambda$ is coercive.
By Ekeland's Variational Principle, there exists a minimizing sequence
$(u_n)$ in the complete metric space
\[
A_\rho:=\{u\in D^{1,2}(\mathbb R^3):\|u\|\ge\rho\}
\]
such that
\[
\Phi_\lambda(u_n)\longrightarrow m_\lambda
\]
and
\begin{equation}\label{eq:local-ekeland}
\Phi_\lambda(u_n)
\le
\Phi_\lambda(v)+\frac1n\|v-u_n\|
\qquad\text{for every }v\in A_\rho.
\end{equation}

We claim that the minimizing sequence remains a positive distance from
$\partial A_\rho$. Otherwise, along a subsequence, $\|u_n\|\to\rho$.
The lower estimate above then gives
\[
\liminf_{n\to\infty}\Phi_\lambda(u_n)
\ge
\frac12\rho^2-C(\rho^p+\rho^q)
=\beta_\rho,
\]
contradicting \eqref{eq:local-minimum-bounds}. Hence there exists
$\eta>0$ such that
\begin{equation}\label{eq:local-away-boundary}
\|u_n\|\ge\rho+\eta
\end{equation}
for all sufficiently large $n$.

Consequently, for every fixed $v\in D^{1,2}(\mathbb R^3)$ and all sufficiently
small $t>0$, both $u_n+tv$ and $u_n-tv$ belong to $A_\rho$. Applying
\eqref{eq:local-ekeland} to these perturbations and letting $t\to0^+$ gives
\[
|\langle\Phi_\lambda'(u_n),v\rangle|
\le \frac1n\|v\|.
\]
Thus $(u_n)$ is a $(PS)_{m_\lambda}$ sequence. By
Lemma~\ref{lem:PS-positive}, up to a subsequence, $u_n\longrightarrow u_\lambda$ strongly in $D^{1,2}(\mathbb R^3)$. Therefore,
\[
\Phi_\lambda'(u_\lambda)=0,
\qquad
\Phi_\lambda(u_\lambda)=m_\lambda,
\qquad
\|u_\lambda\|>\rho.
\]
Since $u_\lambda$ attains the infimum over $A_\rho$ and belongs to its
interior, it is a local minimizer of $\Phi_\lambda$. Moreover,
\begin{equation}\label{eq:local-solution-energy}
0<\Phi_\lambda(u_\lambda)=m_\lambda<\frac{\beta_\rho}{2}.
\end{equation}

Now set
\[
\Gamma_\lambda
=
\{\gamma\in C([0,1],D^{1,2}(\mathbb R^3)):
\gamma(0)=0,\ \gamma(1)=u_\lambda\}
\]
and
\[
c_\lambda
=
\inf_{\gamma\in\Gamma_\lambda}
\max_{t\in[0,1]}\Phi_\lambda(\gamma(t)).
\]
Since $\|u_\lambda\|>\rho$, every path in $\Gamma_\lambda$ intersects the
sphere $\{\|u\|=\rho\}$. By \eqref{eq:local-sphere-barrier}, we conclude $c_\lambda\ge\beta_\rho$. Together with \eqref{eq:local-solution-energy}, this gives
\[
\max\{\Phi_\lambda(0),\Phi_\lambda(u_\lambda)\}
<\frac{\beta_\rho}{2}<c_\lambda.
\]
The Mountain Pass Theorem and Lemma~\ref{lem:PS-positive} therefore provide
a critical point $w_\lambda$ such that
\[
\Phi_\lambda'(w_\lambda)=0,
\qquad
\Phi_\lambda(w_\lambda)=c_\lambda\ge\beta_\rho.
\]
In particular, $0<\Phi_\lambda(u_\lambda)<\Phi_\lambda(w_\lambda)$, so the two solutions are distinct.
\end{proof}

\section{Completion of the proof of the main Theorems}\label{sec:main-proofs}
Now, we are ready to complete the proof of our main results.

\begin{proof}[Proof of Theorem~\ref{thm:intro-negative}]
Fix $\lambda<0$. By Proposition~\ref{prop:negative-mp-level},
$\Phi_\lambda$ has the mountain-pass geometry and
\[
0<c_\lambda<-\frac1{4\lambda}.
\]
Since $-1/4\lambda$ is the only exceptional Palais--Smale level,
$\Phi_\lambda$ satisfies the $(PS)_{c_\lambda}$ condition. Hence the
Mountain Pass Theorem yields a critical point
$u_\lambda\in D^{1,2}(\mathbb R^3)$ such that
\[
\Phi_\lambda(u_\lambda)=c_\lambda>0.
\]
In particular, $u_\lambda\neq0$.

We now turn to the asymptotic behavior of $u_\lambda$ as
$\lambda\to-\infty$.

 Since $0<c_\lambda<-1/4\lambda$ it follows that $c_\lambda\to0$. Furthermore, Lemma~\ref{lem:growth} and $(H_1)$, together with H\"older's inequality and the Sobolev embedding, yield
\begin{equation}\label{eq:MP-asymptotic-growth}
\left|\int_{\mathbb R^3}h(x)F(u_\lambda)\,dx\right|
+
\left|\int_{\mathbb R^3}
h(x)f(u_\lambda)u_\lambda\,dx\right|
\le
C\left(
\|u_\lambda\|^p
+
\|u_\lambda\|^q
\right),
\end{equation}
where $C>0$ is independent of $\lambda$.

We first prove that
\begin{equation}\label{eq:MP-vanishing-gradient}
\|u_\lambda\|\longrightarrow0
\qquad\mbox{as }\lambda\to-\infty.
\end{equation}
Indeed, since $u_\lambda\neq0$ and
$\Phi_\lambda(u_\lambda)=c_\lambda>0$,
we obtain from \eqref{eq:MP-asymptotic-growth}
\[
0<
\frac12\|u_\lambda\|^2
+\frac{\lambda}{4}\|u_\lambda\|^4
+C\left(
\|u_\lambda\|^p
+
\|u_\lambda\|^q
\right).
\]
Dividing by $\|u_\lambda\|^4$ gives
\begin{equation}\label{eq:MP-asymptotic-bound}
\frac{-\lambda}{4}
<
\frac{1}{2\|u_\lambda\|^2}
+
C\left(
\|u_\lambda\|^{p-4}
+
\|u_\lambda\|^{q-4}
\right).
\end{equation}

Suppose, by contradiction, that
\eqref{eq:MP-vanishing-gradient} does not hold.
Then there exist $\varepsilon>0$ and a sequence
$\lambda_n\to-\infty$ such that $\|u_{\lambda_n}\|\ge\varepsilon$ for every $n$. Since $p,q<4$, the right-hand side of \eqref{eq:MP-asymptotic-bound}, evaluated at
$\lambda=\lambda_n$, remains bounded, whereas $-\lambda_n/4\to+\infty$. This contradiction proves \eqref{eq:MP-vanishing-gradient}. In particular, $u_\lambda\longrightarrow0$ strongly in $D^{1,2}(\mathbb R^3)$.

Next, testing $\Phi_\lambda'(u_\lambda)=0$
against $u_\lambda$, we obtain
\[
\left( 1+\lambda\|u_\lambda\|^2 \right)\|u_\lambda\|^2=\int_{\mathbb R^3} h(x)f(u_\lambda)u_\lambda\,dx.
\]
Since $u_\lambda\neq0$, we may divide by
$\|u_\lambda\|^2$. Using
\eqref{eq:MP-asymptotic-growth}, we find
\[
\begin{aligned}
\left|
1+\lambda\|u_\lambda\|^2
\right|
&\le
C\left(
\|u_\lambda\|^{p-2}
+
\|u_\lambda\|^{q-2}
\right).
\end{aligned}
\]
As $p,q>2$, it follows from
\eqref{eq:MP-vanishing-gradient} that
\begin{equation}\label{eq:MP-kirchhoff-limit}
-\lambda\|u_\lambda\|^2\longrightarrow1.
\end{equation}
Consequently,
\[
-\lambda\|u_\lambda\|^4=-\lambda\|u_\lambda\|^2.\|u_\lambda\|^2\longrightarrow0.
\]

Finally, multiplying the identity
$\Phi_\lambda(u_\lambda)=c_\lambda$
by $-\lambda$, we obtain
\[
-\lambda c_\lambda=\frac12
(-\lambda)\|u_\lambda\|^2-\frac14\left((-\lambda)\|u_\lambda\|^2 \right)^2- (-\lambda) \int_{\mathbb R^3}h(x)F(u_\lambda)\,dx.
\]

By \eqref{eq:MP-asymptotic-growth}, it follows that
\[
\begin{aligned}
&-\lambda\left| \int_{\mathbb R^3}h(x)F(u_\lambda)\,dx\right|\le C(-\lambda)\|u_\lambda\|^2
\left( \|u_\lambda\|^{p-2} + \|u_\lambda\|^{q-2} \right)\longrightarrow0,
\end{aligned}
\]
where we have used
\eqref{eq:MP-vanishing-gradient} and
\eqref{eq:MP-kirchhoff-limit}.

Therefore,
\[
\lim_{\lambda\to-\infty}-\lambda c_\lambda
=
\frac12-\frac14
=
\frac14.
\]
Since $-\lambda\to+\infty$, we also conclude that
$c_\lambda\to0$. This completes the proof.
\end{proof}

\begin{proof}[Proof of Theorem~\ref{thm:intro-positive}]
By Theorem~\ref{thm:extremal-geometry},
\[
0<\lambda_0^*<\lambda^*<\infty.
\]
For $0<\lambda<\lambda_0^*$, let $v_\lambda$ be the nontrivial global
minimizer of $\Phi_\lambda$ given by that theorem. Then
$\Phi_\lambda(v_\lambda)<0$. At $\lambda=\lambda_0^*$, we denote by
$v_{\lambda_0^*}$ a nontrivial global minimizer satisfying
$\Phi_{\lambda_0^*}(v_{\lambda_0^*})=0$.

On the other hand, Theorem~\ref{thm:local-multiplicity} provides
$\varepsilon>0$ such that, for every
$\lambda\in(\lambda_0^*,\lambda_0^*+\varepsilon)$, there exists a
positive-energy local minimizer, which we denote by $v_\lambda$.
Therefore $(i)$ follows.

For $0<\lambda\le\lambda_0^*$,
Corollary~\ref{cor:positive-multiplicity} yields a second solution $w_\lambda$ of mountain-pass type with 
\[
\Phi_\lambda(w_\lambda)>0.
\]
Since $\Phi_\lambda(v_\lambda)\le0$ in this range, we have
$\Phi_\lambda(v_\lambda)<\Phi_\lambda(w_\lambda)$. For
$\lambda\in(\lambda_0^*,\lambda_0^*+\varepsilon)$,
Theorem~\ref{thm:local-multiplicity} gives a mountain-pass solution
$w_\lambda$ satisfying
\[
0<\Phi_\lambda(v_\lambda)<\Phi_\lambda(w_\lambda).
\]
This proves $(ii)$.

Finally, $(iii)$ and $(iv)$ follow directly from
Theorem~\ref{thm:extremal-geometry}.
\end{proof}

\begin{proof}[Proof of Theorem~\ref{thm:largest-solution-parameter}]
We first prove the nonexistence assertion under $(F_{\mathrm{nh}})$,
following the argument of Silva \cite[Proposition~6.2]{Silva2020}.
For a related comparison at a degenerate Nehari point, see
Silva and Macedo \cite{SilvaMacedo2018}.
Suppose, by contradiction, that $u\ne0$ is a weak solution of
problem~\eqref{P} at $\lambda=\lambda^*$. By
\eqref{eq:nehari-rayleigh}, $\mathcal R_1(u)=\lambda^*$. Hence the
functional
\[
J(v):=\|v\|^2+\lambda^*\|v\|^4
      -\int_{\mathbb R^3}h(x)f(v)v\,dx
\]
satisfies $J(u)=0$ and $J(v)\ge0$ for every $v\in D^{1,2}(\mathbb R^3)$.

Set $\beta=\lambda^*\|u\|^2$. Since $h$ is locally bounded and
$u\in L^6(\mathbb R^3)$, the growth estimate for $f$ gives
$hf(u)\in L^{6/(m-1)}_{\mathrm{loc}}(\mathbb R^3)$, where
$m=\max\{p,q\}<4$. As $6/(m-1)>3/2$, interior elliptic regularity and
the Sobolev embedding yield a continuous representative of $u$. Moreover,
testing~\eqref{P} with $u$ gives
\[
\int_{\mathbb R^3}h(x)f(u)u\,dx=(1+\beta)\|u\|^2>0.
\]
It follows from $(F_1)$ and the continuity of $h$ and $u$ that there
is a ball $B$ such that $h>0$ and $u\ne0$ on $\overline B$.

Let $\varphi\in C_c^\infty(B)$. For $|t|$ sufficiently small,
$u+t\varphi$ takes values in a compact subinterval of
$\mathbb R\setminus\{0\}$ on $\operatorname{supp}\varphi$. We may
therefore differentiate $J(u+t\varphi)$ at $t=0$. Since $u$ minimizes
$J$, its first variation in this direction vanishes. Together with the
weak equation for $u$, this gives
\[
\begin{cases}
-(1+\beta)\Delta u=h(x)f(u),\\
-(2+4\beta)\Delta u=h(x)\bigl(f(u)+uf'(u)\bigr)
\end{cases}
\qquad\text{in }\mathcal D'(B).
\]
Eliminating $\Delta u$ and using continuity, we obtain
\begin{equation}\label{eq:endpoint-rigidity}
\frac{u(x)f'(u(x))}{f(u(x))}
=\frac{1+3\beta}{1+\beta}
\qquad\text{for every }x\in B.
\end{equation}
Since $hf(u)\ne0$ on $B$, the first equation implies that $u$ is
nonconstant there. Thus $u(B)$ contains an open interval on which
$sf'(s)/f(s)$ is identically equal to $(1+3\beta)/(1+\beta)\in(1,3)$.
This contradicts $(F_{\mathrm{nh}})$.

We now show that there exists $\delta>0$ such that problem~\eqref{P}
has no nontrivial solution for $\lambda\in(\lambda^*-\delta,\lambda^*]$.
Otherwise, there exist $\lambda_n\uparrow\lambda^*$ and corresponding
nontrivial solutions $u_n$. Since $\mathcal R_1(u_n)=\lambda_n$,
$(u_n)$ is a maximizing sequence for $\mathcal R_1$. By
Lemma~\ref{lem:extremal-attainment}, up to a subsequence,
$u_n\to u$ strongly in $D^{1,2}(\mathbb R^3)$ for some $u\ne0$.
Passing to the limit in the weak formulation, we find that $u$ solves
\eqref{P} at $\lambda=\lambda^*$, a contradiction.

It remains to prove that $\lambda_{\max}$ is attained under the
hypotheses $(F_1)$--$(F_3)$ and $(H_1)$--$(H_2)$. Let
$\lambda_n\in\mathcal S$ with $\lambda_n\to\bar\lambda>0$, and let $u_n$
be a corresponding nontrivial solution. By \eqref{eq:rayleigh-growth},
\[
\|u_n\|^2+\lambda_n\|u_n\|^4
=\int_{\mathbb R^3}h(x)f(u_n)u_n\,dx
\le C\bigl(\|u_n\|^p+\|u_n\|^q\bigr).
\]
Since $2<p,q<4$ and $\bar\lambda>0$, the norms $\|u_n\|$ are bounded
above and bounded away from zero. The energies $\Phi_{\bar\lambda}(u_n)$
are bounded by \eqref{eq:mp-weighted-bound}. Furthermore,
\[
\|\Phi_{\bar\lambda}'(u_n)\|
=|\bar\lambda-\lambda_n|\,\|u_n\|^3\longrightarrow0.
\]
Passing to a subsequence along which the energies converge and applying
Lemma~\ref{lem:PS-positive}, we obtain a nonzero critical point of
$\Phi_{\bar\lambda}$. Hence $\bar\lambda\in\mathcal S$, which proves
the relative closedness of $\mathcal S$. Theorem~\ref{thm:intro-positive}
gives $\lambda_0^*<\sup\mathcal S\le\lambda^*$, so that
$\lambda_{\max}\in\mathcal S$. Under $(F_{\mathrm{nh}})$ the
nonexistence result above yields $\lambda_{\max}<\lambda^*$. Finally,
$\mathcal N_\lambda\ne\varnothing$ for $0<\lambda\le\lambda^*$ by
Theorem~\ref{thm:extremal-geometry}(iv).
\end{proof}

\begin{remark}[Equality for distinct asymptotic exponents]\label{rem:gap-counterexample}
Let $2<q<p<4$ and let $h\in C_c^\infty(\mathbb R^3)$ be nonnegative
and not identically zero. For $g(s)=|s|^{p-2}s$, denote by
$\lambda_g^*$ the extremal value of the corresponding Nehari quotient
and let $u_*$ be a maximizer given by Lemma~\ref{lem:extremal-attainment}.
Write $A=\|u_*\|^2$. Differentiating the quotient along $tu_*$ at
$t=1$ gives $(4-p)\int_{\mathbb R^3}h|u_*|^p\,dx=2A$. On the other
hand, $\int_{\mathbb R^3}h|u_*|^p\,dx=A+\lambda_g^*A^2$. Hence
$2+4\lambda_g^*A=p(1+\lambda_g^*A)$. Substituting this identity
into the first variation of the quotient in an arbitrary direction,
we see that $u_*$ solves~\eqref{P} with $f=g$ and $\lambda=\lambda_g^*$.

By interior elliptic regularity, $u_*$ is continuous. Choose
\[
M>\max_{\operatorname{supp}h}|u_*|
\]
and define
\[
f(s)=|s|^{p-2}s\bigl(1+(|s|-M)_+^2\bigr)^{(q-p)/2},
\qquad r_+=\max\{r,0\}.
\]
Then $f$ satisfies $(F_1)$--$(F_3)$ with exponent $p$ at zero and
$q$ at infinity. Since $h\ge0$ and $sf(s)\le |s|^p$, the Nehari
quotient for $f$ is bounded above by that for $g$, with equality at
$u_*$. Thus the two quotients have the same extremal value.
Moreover, $f(u_*)=g(u_*)$ on $\operatorname{supp}h$, so $u_*$ also
solves the problem with $f$ at this value. Consequently,
$\lambda_{\max}=\lambda^*$.
\end{remark}

\begin{proof}[Proof of Theorem~\ref{thm:zero-asymptotics}]
By \eqref{eq:mp-weighted-bound},
\[
\Phi_0(u)\ge \frac12\|u\|^2-C\bigl(\|u\|^p+\|u\|^q\bigr).
\]
Since $p,q>2$, there exist $\rho,\eta>0$ such that
\[
\Phi_0(u)\ge\eta\qquad\text{whenever }\|u\|=\rho.
\]
By $(H_2)$, there exists a nonempty open set
$U\subset\mathbb R^3$ such that $h>0$ in $U$. Choose
$0\ne\varphi\in C_c^\infty(U)$. From $(F_3)$, there exist $M,c>0$
such that $F(s)\ge c|s|^q$ for $|s|\ge M$, and therefore
\[
\Phi_0(t\varphi)
=
\frac{t^2}{2}\|\varphi\|^2
-\int_{\mathbb R^3}h(x)F(t\varphi)\,dx
\longrightarrow-\infty
\]
as $t\to\infty$. Hence we may choose $T>0$ such that, for
$e=T\varphi$,
\[
\|e\|>\rho,\qquad \Phi_0(e)<0.
\]
Let
\[
\Gamma=
\{\gamma\in C([0,1],D^{1,2}(\mathbb R^3)):
\gamma(0)=0,\ \gamma(1)=e\}
\]
and define
\[
c_0=\inf_{\gamma\in\Gamma}\max_{t\in[0,1]}
\Phi_0(\gamma(t)).
\]
Then $c_0\ge\eta>0$. By Proposition~\ref{prop:zero-PS}, $\Phi_0$
satisfies the Palais--Smale condition, and the Mountain Pass Theorem
provides $u_0\ne0$ such that
\[
\Phi_0'(u_0)=0,\qquad \Phi_0(u_0)=c_0.
\]
We first prove $(i)$. For $\lambda<0$, since
$\Phi_\lambda\le\Phi_0$, we have $c_\lambda\le c_0$. Moreover, if
$\lambda_1<\lambda_2\le0$, then
$\Phi_{\lambda_1}\le\Phi_{\lambda_2}$, and hence
$c_{\lambda_1}\le c_{\lambda_2}$. Therefore
\[
c_-:=\lim_{\lambda\to0^-}c_\lambda
\]
exists. Since $c_\lambda>0$ for every $\lambda<0$, fixing any
$\bar\lambda<0$ gives
\[
0<c_{\bar\lambda}\le c_\lambda\le c_0
\qquad\text{for }\bar\lambda\le\lambda<0,
\]
and consequently $0<c_-\le c_0$.

We claim that $(u_\lambda)$ is bounded as $\lambda\to0^-$. Otherwise,
there would exist $\lambda_n\to0^-$ such that
$\|u_{\lambda_n}\|\to\infty$. Since
$\Phi_{\lambda_n}(u_{\lambda_n})=c_{\lambda_n}$ is bounded,
Lemma~\ref{lem:zero-blowup-scale} yields
\[
\lambda_n\|u_{\lambda_n}\|^2
\longrightarrow\frac{2(q-2)}{4-q}>0,
\]
which contradicts $\lambda_n<0$.

We now prove $(ii)$. Since $\Phi_\lambda\ge\Phi_0$ for $\lambda>0$,
we have $c_\lambda\ge c_0$. Conversely, given $\varepsilon>0$, choose
$\gamma_\varepsilon\in\Gamma$ such that
\[
\max_{t\in[0,1]}\Phi_0(\gamma_\varepsilon(t))
<c_0+\frac{\varepsilon}{2}.
\]
Since $\gamma_\varepsilon([0,1])$ is compact and
$\Phi_\lambda\to\Phi_0$ uniformly on this set as $\lambda\to0^+$, for
all sufficiently small $\lambda>0$,
\[
c_\lambda\le
\max_{t\in[0,1]}\Phi_\lambda(\gamma_\varepsilon(t))
<c_0+\varepsilon.
\]
Therefore $c_\lambda\to c_0$ as $\lambda\to0^+$.

Let $\lambda_n\to0^+$ and write $c_n=c_{\lambda_n}$ and
$w_n=w_{\lambda_n}$. Thus, for each $n$ we
can find a path $\varphi_n\in\Gamma_\lambda=\Gamma$ and $v_n\in D^{1,2}(\mathbb R^3)$ such that
\[
\Phi_{\lambda_n}(v_n)
=\max_{t\in[0,1]}\Phi_{\lambda_n}(\varphi_n(t)),\qquad
\Phi_{\lambda_n}(v_n)-c_n\longrightarrow0,\qquad
\|v_n-w_n\|\longrightarrow0,
\]
with $\Phi_0(v_n)\to c_0$. Hence
\[
\frac{\lambda_n}{4}\|v_n\|^4
=\Phi_{\lambda_n}(v_n)-\Phi_0(v_n)\longrightarrow0.
\]
In particular, $\lambda_n^{1/4}\|v_n\|\to0$. Since
$\|v_n-w_n\|\to0$,
\[
\lambda_n^{1/4}\|w_n\|\le \lambda_n^{1/4}\|v_n\|+\lambda_n^{1/4}\|w_n-v_n\|\longrightarrow0,
\]
and therefore $\lambda_n\|w_n\|^4\to0$.

We claim that $(w_n)$ is bounded. Otherwise, up to a subsequence,
$\|w_n\|\to\infty$. Since
$\Phi_{\lambda_n}(w_n)=c_n\to c_0$, Lemma~\ref{lem:zero-blowup-scale}
gives
\[
\lambda_n\|w_n\|^2
\longrightarrow\frac{2(q-2)}{4-q}>0.
\]
On the other hand,
\[
\lambda_n\|w_n\|^2
=
\frac{\lambda_n\|w_n\|^4}{\|w_n\|^2}
\longrightarrow0,
\]
which is a contradiction. Thus $(w_n)$ is bounded in
$D^{1,2}(\mathbb R^3)$.

We now complete the proof of $(i)$ and $(ii)$. Let $\lambda_n\to0$
and let $z_n=u_{\lambda_n}$ if $\lambda_n<0$, or
$z_n=w_{\lambda_n}$ if $\lambda_n>0$. By the boundedness established
above, up to a subsequence,
$z_n\rightharpoonup z_0$ in $D^{1,2}(\mathbb R^3)$ and
$\lambda_n\|z_n\|^2\to0$. Passing to the limit in the weak formulation
and using Lemma~\ref{lem:mp-compact-nonlinearity}, we obtain
$\Phi_0'(z_0)=0$.

Testing $\Phi_{\lambda_n}'(z_n)=0$ against $z_n-z_0$, we have
\[
(1+\lambda_n\|z_n\|^2)
\int_{\mathbb R^3}\nabla z_n\cdot\nabla(z_n-z_0)\,dx
=
\int_{\mathbb R^3}h(x)f(z_n)(z_n-z_0)\,dx.
\]
The right-hand side tends to zero by
Lemma~\ref{lem:mp-compact-nonlinearity}, while
$1+\lambda_n\|z_n\|^2\to1$. Hence
$z_n\to z_0$ strongly in $D^{1,2}(\mathbb R^3)$.

If $\lambda_n\to0^-$, we denote the limit by $u_0^-$. Then
\[
\Phi_0(u_0^-)
=\lim_{n\to\infty}\Phi_{\lambda_n}(u_{\lambda_n})
=c_->0,
\]
so $u_0^-\ne0$, proving $(i)$.

If $\lambda_n\to0^+$, we denote the limit by $u_0^+$. Since
$c_{\lambda_n}\to c_0$,
\[
\Phi_0(u_0^+)
=\lim_{n\to\infty}\Phi_{\lambda_n}(w_{\lambda_n})
=c_0.
\]
Thus $u_0^+$ is a mountain-pass solution of the zero-parameter problem,
and $(ii)$ follows.

To prove $(iii)$, let $M>0$. Since $\Phi_0$ is unbounded from below,
choose $z\in D^{1,2}(\mathbb R^3)$ such that $\Phi_0(z)<-2M$.
As $\Phi_\lambda(z)\to\Phi_0(z)$ when $\lambda\to0^+$, we have
$\Phi_\lambda(z)<-M$ for all sufficiently small $\lambda>0$. Since
$v_\lambda$ is a global minimizer,
\[
\Phi_\lambda(v_\lambda)\le\Phi_\lambda(z)<-M.
\]
Hence $\Phi_\lambda(v_\lambda)\to-\infty$ as $\lambda\to0^+$.

If $\|v_\lambda\|$ remained bounded along a sequence
$\lambda\to0^+$, the growth estimate for $F$ would imply that
$\Phi_\lambda(v_\lambda)$ remains bounded, a contradiction. Therefore
\[
\|v_\lambda\|\longrightarrow\infty
\qquad\text{as }\lambda\to0^+,
\]
which proves $(iii)$.
\end{proof}
\section{Concluding remarks}\label{sec:concluding-remarks}

In this paper, we studied the nonhomogeneous Kirchhoff problem~\eqref{P} in \(\mathbb R^3\) for both negative and positive values of the parameter \(\lambda\). For \(\lambda<0\), we identified the exceptional Palais--Smale level and obtained a mountain-pass solution for every negative parameter, together with its asymptotic behavior as \(\lambda\to-\infty\). For \(\lambda>0\), two extremal parameters \(0<\lambda_0^*<\lambda^*\) describe the transition between minimization, multiplicity and nonexistence. We also analyzed the limiting regime \(\lambda\to0\), where the mountain-pass solutions remain compact, whereas the minimizing solutions satisfy
\[
\|v_\lambda\|\to\infty
\qquad\text{and}\qquad
\Phi_\lambda(v_\lambda)\to-\infty
\quad\text{as }\lambda\to0^+.
\]

A complete description of the solution set remains open. In particular, it would be interesting to determine whether problem~\eqref{P} admits a nontrivial solution for every \(\lambda\in(0,\lambda_{\max})\). A main difficulty in extending the present multiplicity result up to \(\lambda_{\max}\) comes from the loss of homogeneity. In the homogeneous power case, the energy functional takes a fixed value on the degenerate part of the Nehari set, which provides a natural variational separation between its different components. No analogous identity is available for the general nonhomogeneous nonlinearities considered here, and hence the same continuation argument cannot be directly applied. Another question is whether \(c_-=c_0\) and whether the limiting mountain-pass solutions obtained as \(\lambda\to0^-\) and \(\lambda\to0^+\) necessarily coincide.

\section*{Statements and Declarations}

\subsection*{Funding}
Thiago Ferreira Cacau was supported by a fellowship from FAPEAM
(with funding from the Government of the State of Amazonas, Brazil).
Edson Alves da Silva Júnior was supported by a fellowship from FAPEAM
(with funding from the Government of the State of Amazonas, Brazil).

\subsection*{Data Availability}
No datasets were generated or analysed during the current study.

\subsection*{Competing Interests}
The authors declare no competing interests.

\bibliographystyle{amsplain}
\bibliography{kirchhoff_references}
\end{document}